\documentclass[11pt]{article}

\usepackage[T1]{fontenc}
\usepackage{lmodern}
\usepackage{amsmath,amssymb,amsthm,mathtools}
\usepackage{microtype}
\usepackage{tikz}
\usepackage[unicode,hidelinks]{hyperref}
\usepackage{bookmark}

\newtheorem{theorem}{Theorem}
\newtheorem{lemma}[theorem]{Lemma}

\newtheorem{observation}[theorem]{Observation}
\newtheorem{conjecture}[theorem]{Conjecture}

\usepackage[nameinlink]{cleveref}
\crefname{theorem}{Theorem}{Theorems}
\Crefname{theorem}{Theorem}{Theorems}
\crefname{lemma}{Lemma}{Lemmas}
\Crefname{lemma}{Lemma}{Lemmas}
\crefname{claim}{Claim}{Claims}
\Crefname{claim}{Claim}{Claims}
\crefname{observation}{Observation}{Observations}
\Crefname{observation}{Observation}{Observations}
\crefname{conjecture}{Conjecture}{Conjectures}
\Crefname{conjecture}{Conjecture}{Conjectures}

\crefname{section}{Section}{Sections}
\Crefname{section}{Section}{Sections}
\crefname{subsection}{Subsection}{Subsections}
\Crefname{subsection}{Subsection}{Subsections}

\DeclareMathOperator{\ex}{ex}
\newcommand*{\eqdef}{\stackrel{\mbox{\normalfont\tiny def}}{=}}

\newcommand*{\p}{\mathbb{P}}
\newcommand*{\E}{\mathbb{E}}

\title{A very short disproof of Erd\H{o}s Problem \#113}
\author{Zichao Dong\thanks{Delft Institute of Applied Mathematics, Delft University of Technology, Netherlands. 
		The author is supported by an NWO Vidi grant awarded to Anurag Bishnoi (VI.Vidi.243.039). 
		\texttt{zichaodong@tudelft.nl}.}}
\date{}

\makeatletter
\renewcommand{\@maketitle}{%
	\begingroup
	\centering
	\null\vskip 1.4em
	{\LARGE \@title\par}%
	\vskip 0.6em
	{\large \@author\par}%
	\vskip 0.5em
	\endgroup
}
\makeatother

\newcommand{\drawH}{%
	\coordinate (x1) at (-3, .56);
	\coordinate (x2) at (-3,-.56);
	\coordinate (y1) at (-2, 1);
	\coordinate (y2) at (-2, 0);
	\coordinate (y3) at (-2,-1);
	\coordinate (z1) at (-1, .56);
	\coordinate (z2) at (-1,-.56);
	\coordinate (w)  at (0,0);
	\foreach \i in {1,2}
	\foreach \j in {1,2,3} \draw (x\i) -- (y\j);
	\draw (y1) -- (z1) -- (y2) -- (z2) -- (y3)
	(z1) -- (w) -- (z2);
	\foreach \u in {x1,x2,y1,y2,y3,z1,z2,w} \fill (\u) circle (1.5pt);
}

\begin{document}
	
	\maketitle
	
	\begin{abstract}
		Erd\H{o}s and Simonovits conjectured that a bipartite graph $H$ satisfies $\ex(n,H)=O(n^{3/2})$ if and only if $H$ is $2$-degenerate. Janzer disproved this conjecture, and Dong, Gao, and Liu subsequently gave a shorter disproof. In this note, we present a very short, self-contained disproof combining their construction with a first-moment argument discovered by AI. 
	\end{abstract}
	\vspace{0.65em}
	
	For a graph $H$, let $\ex(n,H)$ denote the maximum number of edges in an $n$-vertex graph containing no copy of $H$. A graph is \emph{$2$-degenerate} if every nonempty subgraph has a vertex of degree at most two. The following conjecture appears as Erd\H{o}s Problem~\href{https://www.erdosproblems.com/113}{\#113} in Bloom's collection~\cite{Bloom}. 
	
	\begin{conjecture}[Erd\H{o}s--Simonovits, 1981~\cite{E81}] \label[conjecture]{conj:ES}
		For every bipartite graph $H$, we have
		\[
		\ex(n, H) = O(n^{3/2}) \quad\Longleftrightarrow\quad \text{$H$ is $2$-degenerate}. 
		\]
	\end{conjecture}
	
	Erd\H{o}s offered \$250/\$500 for a proof/disproof~\cite{E93,Janzer}.
	Janzer~\cite{Janzer} disproved the \emph{only if} direction, and OpenAI~\cite{openai} later disproved the \emph{if} direction.
	Following Dong, Gao, and Liu~\cite{DGL}, we compare the extremal numbers of the graphs $H$ and $H^*$ below to show that the two implications cannot both hold. 
	
	\begin{center}
		\begin{tikzpicture}[
			x=1.18cm, y=.94cm, line width=.6pt, font=\small,
			figcaption/.style={font=\footnotesize, anchor=base, inner sep=0pt}
			]
			\begin{scope}[xshift=-6.2cm]
				\drawH
				\node at (0.24,0.05) {$v^*$};
				\node[figcaption] at (-1.5,-1.52)
				{\textbf{Figure a.} The graph $H$.};
			\end{scope}
			
			\drawH
			\begin{scope}[xscale=-1]
				\drawH
			\end{scope}
			\node[above=1pt] at (0.08,-0.02) {$v^*$};
			\node[figcaption] at (0,-1.52)
			{\textbf{Figure b.} The graph $H^*$, two copies of $H$ glued at $v^*$.};
		\end{tikzpicture}
	\end{center}
	
	\begin{observation}\label[observation]{obs:degree}
		The graph $H$ is $2$-degenerate, whereas $H^*$ is not (since it has minimum degree $3$). 
	\end{observation}
	
	\begin{theorem}\label{thm:main}
		Either $H$ or $H^*$ is a counterexample to \Cref{conj:ES}. 
	\end{theorem}
	
	\begin{lemma}\label[lemma]{lem:key}
		Every $n$-vertex $H^*$-free graph $G$ has an $H$-free subgraph $\widetilde{G}$ with $e(\widetilde{G}) \ge \frac{e(G) - 7n}{2^{16}}$. 
	\end{lemma}
	
	\newpage
	
	\begin{proof}[Proof of \Cref{thm:main} assuming \Cref{lem:key}]
		Suppose to the contrary that \Cref{conj:ES} holds for both $H$ and $H^*$. Then the following implications contradict \Cref{obs:degree}. 
		\begin{align*}
			\text{$H$ is $2$-degenerate} &\implies \ex(n, H) = O(n^{3/2}) &&\text{by \Cref{conj:ES} ``$\Longleftarrow$''} \\
			&\implies \ex(n, H^*) = O(n^{3/2}) &&\text{by \Cref{lem:key}} \\
			&\implies \text{$H^*$ is $2$-degenerate} &&\text{by \Cref{conj:ES} ``$\Longrightarrow$''}. \qedhere
		\end{align*}
	\end{proof}
	
	\begin{proof}[Proof of \Cref{lem:key}]
		Let $V(G)$ and $E(G)$ be the vertex set and edge set of $G$, respectively. For any $v \in V(G)$, if there is a copy of $H$ in which $v$ appears as $v^*$, then we arbitrarily fix such an $H$-copy and denote by $U_v \subset V(G)$ those $7$ vertices other than $v$ in that copy. Set $U_v \eqdef \varnothing$ otherwise. 
		
		The idea is to separate $v$ and $U_v$ into different parts. Then the part containing $v$ cannot contain a copy of $H$ rooted at $v$, for such a copy together with the one fixed for $v$ would form a copy of $H^*$. 
		
		Include each $v \in V(G)$ in $W$ independently with probability $1/2$. Then, the induced subgraph $\widetilde{G} \eqdef G[\widetilde{W}]$ is $H$-free, where $\widetilde{W} \eqdef \{w \in W : U_w \cap W = \varnothing\}$. It suffices to bound $e(\widetilde{G})$ from below. 
		
		For each edge $xy \in E(G)$, we distinguish two cases. 
		\vspace{-0.5em}
		\begin{itemize}
			\item If $x \notin U_y$ and $y \notin U_x$, then we have $\p \bigl( xy \in E(\widetilde{G}) \bigr) = 2^{-2} \cdot 2^{-|U_x \cup U_y|} \ge 2^{-16}$. 
			\vspace{-0.5em}
			\item If $x \in U_y$ or $y \in U_x$, then there are at most $\sum_{v \in V(G)} |U_v| \le 7n$ such edges. 
		\end{itemize}
		\vspace{-0.5em}
		By linearity of expectation, we have $\E \bigl( e(\widetilde{G}) \bigr) \ge \frac{e(G) - 7n}{2^{16}}$, as desired. 
	\end{proof}
	
	\paragraph{AI disclosure.} While preparing math olympiad training notes on Chernoff bounds, I discussed with ChatGPT 6.3 how to turn the argument in~\cite{DGL} into a sequence of exercises. To my surprise, it pointed out that the gluing step could be proved by a simple first-moment argument. I subsequently worked through the argument and wrote this note. I take full responsibility for its contents. 
	
	\begingroup
	\footnotesize
	\linespread{1.1}\selectfont
	
	\endgroup
	
\end{document}